\documentclass[11pt,reqno]{amsart}
\usepackage[a4paper,margin=29mm]{geometry}
\usepackage{amsmath,amssymb,mathtools}
\usepackage{microtype}
\usepackage[hidelinks]{hyperref}
\allowdisplaybreaks[2]
\newtheorem{theorem}{Theorem}[section]
\newtheorem{lemma}[theorem]{Lemma}
\newtheorem{proposition}[theorem]{Proposition}
\newtheorem{corollary}[theorem]{Corollary}
\theoremstyle{remark}
\newtheorem{remark}[theorem]{Remark}
\newtheorem{example}[theorem]{Example}
\numberwithin{equation}{section}

\newcommand{\R}{\mathbb R}
\newcommand{\A}{\mathcal A}
\newcommand{\LL}{\mathcal L}
\newcommand{\D}{\mathcal D}
\newcommand{\dd}{\,\mathrm d}
\newcommand{\PV}{\operatorname{P.V.}}
\newcommand{\supp}{\operatorname{supp}}
\newcommand{\Istar}{I_*}
\newcommand{\qs}{q_*}

\makeatletter
\AtBeginDocument{\let\uppercasenonmath\@gobble}
\makeatother
\title[The Critical Serrin Exponent for Sums of Local and Fractional $p$-Laplacians]
{The Critical Serrin Exponent for Lane--Emden Inequalities Driven by Sums of Local and Fractional \texorpdfstring{$p$}{p}-Laplacians}
\author{Hua Zhu}
\address{School of Mathematics and Physics, Southwest University of Science and Technology, Mianyang, Sichuan, 621010, People's Republic of China}
\email{zhuhmaths@mail.ustc.edu.cn}
\date{}
\hypersetup{pdfauthor={Hua Zhu},pdftitle={The Critical Serrin Exponent For Lane-Emden Inequalities Driven By Sums Of Local And Fractional p-Laplacians}}

\begin{document}
\begin{abstract}
We study the Lane--Emden inequality
\[
 \sum_{i=1}^{m}a_i(-\Delta)^{s_i}_{p_i}u\geq u^{q_*}
 \quad\text{in }\R^N,
\]
where $N\geq2$, $a_i>0$, $0<s_i\leq1$, $p_i>1$ and
$\max_i s_ip_i<N$. We take $(-\Delta)^1_p=-\Delta_p$ and put
$\kappa=\max_i (N-s_ip_i)/(p_i-1)$, $q_*=N/\kappa$.
We prove that every nonnegative continuous weak supersolution
in the natural local Sobolev and tail class vanishes identically.
This completes the general existence--nonexistence dichotomy
of Del Pezzo, Pichucho and Quaas at the critical exponent.
A bounded radial barrier with profile $r^{-\kappa}(1+r^{-\varepsilon})$
at infinity yields the exact power lower bound by exterior
comparison. A second barrier with profile $r^{-\kappa}(\log r)^\alpha$
gives a logarithmic improvement, contradicting the contact estimate.
The proof accommodates different orders and nonlinear homogeneities,
including $1<p_i<2$, without assuming radial symmetry or global
finite energy of the supersolution.
\end{abstract}
\maketitle

\section{Introduction and main results}
\subsection{Background and relation to earlier work}

For nonnegative entire supersolutions of Lane--Emden
inequalities, the relevant threshold is the Serrin exponent.
It differs from the Sobolev exponent governing the corresponding
variational equations. In the fractional quasilinear case,
this threshold is related to the decay of fundamental solutions;
see Del Pezzo and Quaas \cite{DQ} and Liu \cite{Liu}.
For the local $p$-Laplacian with $1<p<N$, the Serrin exponent
is $N(p-1)/(N-p)$; see Mitidieri and Pohozaev \cite{MP}
and Serrin and Zou \cite{SZ}.

We consider the finite sum
\begin{equation}\label{eq:operator}
 \LL u=\sum_{i=1}^{m}a_i\A_{s_i,p_i}u,\qquad
 a_i>0,\quad m\in\mathbb N,
\end{equation}
where $N\in\mathbb N$, $N\geq2$, $0<s_i\leq1$, $1<p_i<\infty$,
$\max_i s_ip_i<N$. For $0<s<1$, set
\begin{equation}\label{eq:frac}
 \A_{s,p}u(x)=(-\Delta)^s_pu(x)
 =2\PV\int_{\R^N}
 \frac{J_p(u(x)-u(y))}{|x-y|^{N+sp}}\dd y,\qquad
 J_p(z)=|z|^{p-2}z,\quad J_p(0)=0.
\end{equation}
At the local endpoint we set
\[
 \A_{1,p}u=-\Delta_p u
 =-\operatorname{div}(|\nabla u|^{p-2}\nabla u).
\]
The positive normalization constants of the individual operators
can be incorporated into the coefficients $a_i$. Let
$F=\{i:s_i<1\}$ and $I_{\rm loc}=\{i:s_i=1\}$; either set may be empty.
Define
\begin{equation}\label{eq:kappa}
 \kappa_i=\frac{N-s_ip_i}{p_i-1},\qquad
 \kappa=\max_{1\leq i\leq m}\kappa_i,\qquad
 \qs=\frac{N}{\kappa}.
\end{equation}
In particular, $\kappa>0$ and $\qs>0$.

Del Pezzo, Pichucho and Quaas \cite[Theorem 1.1]{DPQ}
established the nonexistence of nontrivial nonnegative continuous
weak supersolutions of $\LL u\geq u^q$ for $0<q<\qs$,
and the existence of positive weak supersolutions for $q>\qs$.
Their result includes local and nonlocal terms. In
\cite[Remark 5.11]{DPQ}, they leave $q=\qs$ open for general
sums and suggest strengthening the power lower bound by a
logarithmic factor. The difficulty concerns the indices
with $\kappa_i=\kappa$: even obtaining decay of order
$|x|^{-\kappa}$ from below is delicate, since flattening a
fundamental solution near the origin can introduce an error
of the wrong sign.

Several special cases of the endpoint have already been studied.
For a single fractional operator, Liu \cite[Theorem 1.2(ii)]{Liu}
states the nonexistence result in a local fractional Sobolev class.
In \cite[Remark 5.11]{DPQ}, the authors point out a difficulty
with the normalization of the lower bound in
\cite[Theorem 3.13]{Liu}. We do not use that lower bound.

For the linear mixed operator $-\Delta+(-\Delta)^s$,
Guo, Li and Xie \cite[Theorem 1.1]{GLX} establish the endpoint
for distributional supersolutions when $N\geq3$ and $q>1$.
Kim and Lee \cite[Theorem 1.1]{KL} treat linear nonlocal operators
with even kernels bounded above by $\Lambda|z|^{-N-2s}$,
without a positive lower bound. In
\cite[Corollary 1.4]{KL}, they extend the result to sums of
fractional Laplacians and a possible local Laplacian, allowing
signed coefficients and signed supersolutions with reaction
$|u|^q$. In particular, if all $p_i=2$ and at least one $s_i<1$,
then $\kappa=N-2s_{\min}$, where $s_{\min}=\min_i s_i$.
Our threshold $q_*=N/(N-2s_{\min})$ coincides with theirs;
the weak formulation for $p_i=2$ reduces to their distributional
formulation by symmetry. The case of a purely local Laplacian
is classical. Thus the linear cases of our theorem are known.
Jleli and Samet \cite{JS} also recover the fractional linear
endpoint from an integral criterion for general reactions.

The argument of Kim and Lee for mixed orders
(\cite[Proposition 1.2 and Section 4.4]{KL}) estimates the
formal adjoint on rescaled test functions, using the smallest
order to control the faster-decaying terms. The transfer of
the operator to the test function relies on linearity.
In the nonlinear case with different $p_i$, the individual
terms have different amplitude homogeneities and cannot in
general be combined into one fractional $p$-Laplacian-type
operator with a fixed kernel. Even for a common $p$, a sum
of kernels of distinct fractional orders has different dominant
powers at zero and infinity, so no single power bounds it
globally. Hence the single-order kernel condition alone does
not give the general mixed-order nonlinear result.

For local double-phase operators, Bhakta, Biswas and Filippucci
\cite{BBF} prove the endpoint under additional restrictions.
Aghajani, Cowan and Kinnunen \cite[Proposition 4.5]{ACK}
establish the sharp exterior-domain nonexistence threshold for
$-\Delta_Pu-\Delta_Qu\geq |x|^\delta f(u)$, with
$1<P\leq Q$, $P<N$ and $\delta>-P$, under a lower growth
condition on $f$ near zero. Taking $\delta=0$ and $f(u)=u^\theta$
gives the critical exponent $N(P-1)/(N-P)$ without an upper
restriction on $Q$. Their proof uses a logarithmic lower bound,
and they also discuss extending their method to finite sums of
local $p_i$-Laplacians. Thus logarithmic lower bounds are
already part of the local theory.
For the corresponding equation $-\Delta_Pu-\Delta_Qu=u^\theta$
in $\R^N$, Zhou and Zhu \cite[Theorem 1.1]{ZZ} use the vector
field method to prove nonexistence of positive weak solutions
when $1<P<Q$, $P<N$ and $Q-1<\theta<NP/(N-P)-1$.
Their result concerns the equation in the Sobolev-subcritical
range rather than the Serrin endpoint for supersolutions.

For nonlinear fractional sums, Garain and Lindgren
\cite[Corollary 1.4]{GL} derive a Liouville theorem for bounded
solutions of the homogeneous fractional $(p,q)$-Laplace equation
from H\"older estimates, under restrictions on the parameters.
The variational problems for two fractional operators in
Perera and Sportelli \cite{PS}, and for $-\Delta_P+(-\Delta)^s_Q$
in Malhotra, Gupta and Sreenadh \cite[Corollary 1.5]{MGS},
are studied by means of Pohozaev identities. Their nonexistence
results concern equations in energy spaces, rather than the
Serrin endpoint for general supersolutions. In the single
fractional case, Wang and Xie \cite{WX} treat the equation
in the Sobolev-subcritical range $0<q<Np/(N-sp)-1$ for $sp<N$.

We prove the endpoint left open in \cite[Remark 5.11]{DPQ},
with no relation required between the orders and homogeneities.
The point is to handle genuinely nonlinear sums, including
local--nonlocal combinations. A supersolution for the sum
need not be a supersolution for any individual term, so
the known single-operator theorems do not suffice.
We construct a bounded radial barrier of order $|x|^{-\kappa}$
on which every summand is strictly negative outside a fixed
ball. Having the sign for each term separately permits the
different amplitude and spatial scalings in
\cite[Remark 2.3]{DPQ}. Exterior comparison and a logarithmic
barrier then give the required improvement of the lower bound.
The estimates remain valid when $1<p_i<2$ and when several
indices attain $\kappa$. We also compute the leading
logarithmic coefficient for each such index.

\subsection{Weak formulation and statements of the main results}

For $s\in(0,1)$ and $p>1$, let
\[
 L^{p-1}_{sp}(\R^N)=
 \left\{v\in L^{p-1}_{\mathrm{loc}}(\R^N):
 \int_{\R^N}\frac{|v(x)|^{p-1}}{(1+|x|)^{N+sp}}\dd x<\infty\right\}.
\]
For an open set $\Omega\subset\R^N$ define
\begin{equation}\label{eq:domain}
 \D_{\LL}(\Omega)=
 \bigcap_{i\in F}
 \left(W^{s_i,p_i}_{\mathrm{loc}}(\Omega)
 \cap L^{p_i-1}_{s_ip_i}(\R^N)\right)
 \ \cap\ \bigcap_{i\in I_{\rm loc}}W^{1,p_i}_{\mathrm{loc}}(\Omega).
\end{equation}
For $q>0$, a nonnegative function $u\in\D_{\LL}(\R^N)\cap C(\R^N)$
is a weak supersolution of $\LL u\geq u^q$ if
\[
\begin{split}
 &\sum_{i\in F}a_i\iint_{\R^N\times\R^N}
 \frac{J_{p_i}(u(x)-u(y))(\varphi(x)-\varphi(y))}
 {|x-y|^{N+s_ip_i}}\dd x\dd y\\
 &\quad+\sum_{i\in I_{\rm loc}}a_i\int_{\R^N}
 |\nabla u|^{p_i-2}\nabla u\cdot\nabla\varphi\dd x
 \ \geq\int_{\R^N}u^q\varphi\dd x
 \end{split}
\]
for every nonnegative $\varphi\in C_c^\infty(\R^N)$.
An empty intersection in \eqref{eq:domain} imposes no condition.
All functions in the entire-space problem are defined on $\R^N$.
For a weak inequality on an open subset, the test functions
are supported in that subset, but the nonlocal double integrals
are still taken over $\R^N\times\R^N$.

The weak formulation is well defined. Choose a bounded open
set $U$ with $\supp\varphi\Subset U$. On $U\times U$,
H\"older's inequality bounds the absolute value of the fractional
form by
\[
 [u]_{W^{s,p}(U)}^{p-1}[\varphi]_{W^{s,p}(U)},
\]
where $[v]_{W^{s,p}(U)}^p=
\iint_{U\times U}|v(x)-v(y)|^p|x-y|^{-N-sp}\dd x\dd y$.
For the cross terms, the distance of $\supp\varphi$ from
$\R^N\setminus U$ and the tail condition control the integral
of $|u(y)|^{p-1}$ against the kernel. The remaining part is
finite by local boundedness of $u$. H\"older's inequality
also gives finiteness of the local forms, and continuity on
compact sets gives finiteness of the reaction integral.

The main result is the following.

\begin{theorem}[Critical Liouville theorem]\label{thm:main}
Let $\LL$ be given by \eqref{eq:operator} under the above
assumptions and let $\qs$ be defined by \eqref{eq:kappa}.
If $u\in\D_{\LL}(\R^N)\cap C(\R^N)$ is a nonnegative weak
supersolution of
\[
 \LL u\geq u^{\qs}\qquad\text{in }\R^N,
\]
then $u\equiv0$.
\end{theorem}

Together with \cite[Theorem 1.1 and Remark 2.4]{DPQ},
Theorem \ref{thm:main} gives the following dichotomy.

\begin{corollary}[Sharp existence threshold]\label{cor:sharp}
Under the operator assumptions of Theorem \ref{thm:main}, the inequality
$\LL u\geq u^q$ in $\R^N$, with $q>0$, admits a positive continuous weak
supersolution if and only if $q>\qs$. For $0<q\leq\qs$,
every nonnegative continuous weak supersolution is identically zero.
\end{corollary}

For a sum of two operators with parameters $(s,p)$ and $(t,r)$,
the threshold is
\[
 q_*=\min\left\{\frac{N(p-1)}{N-sp},
                  \frac{N(r-1)}{N-tr}\right\}.
\]
No further relation between the orders or homogeneities is
required, and either order may be one. This threshold concerns
supersolutions, not the classification of solutions to the
associated equation.

\subsection{Outline of the proof}
Introduce the set of critical indices and the excess decay exponents
\[
 \Istar=\{i:\kappa_i=\kappa\},\qquad
 d_i=(p_i-1)(\kappa-\kappa_i).
\]
Then
\begin{equation}\label{eq:balance}
 \kappa(p_i-1)+s_ip_i=N+d_i,\qquad
 d_i\geq0,\quad d_i=0\ \Longleftrightarrow\ i\in\Istar.
\end{equation}
The exponent $d_i$ records the extra decay beyond $R^{-N}$.
It is zero precisely for a critical index. A first barrier
$w_0\sim |x|^{-\kappa}$ satisfies $\A_{s_i,p_i}w_0<0$
outside a fixed ball for every $i$. Multiplication by a positive
constant preserves these signs. Exterior comparison, also applied
to dilates of $w_0$, gives the power lower bound and the doubling
estimate. For sufficiently small $B>0$, a second barrier
$w_1\sim |x|^{-\kappa}(\log|x|)^\alpha$ satisfies
$\LL(Bw_1)\leq u^{\qs}$ outside a large ball. Comparison now
improves the lower bound by a logarithmic factor, contradicting
the contact estimate of \cite[Proposition 5.9]{DPQ}.

\section{Preliminaries and auxiliary estimates}

Throughout, $B_R$ denotes the ball centered at the origin
with radius $R$, and $C,c>0$ denote constants that may change
from line to line. Unless stated otherwise, constants in
barrier estimates are independent of the radius $R$.
We write $A\asymp B$ if $cB\leq A\leq CB$ for positive
constants $c$ and $C$ independent of the relevant variables.

\subsection{Comparison and estimates for supersolutions}

We recall two estimates from \cite{DPQ} for the operator
\eqref{eq:operator}. Positive coefficients are allowed by
\cite[Remark 2.4]{DPQ}.

\begin{proposition}[Strong minimum principle and contact estimate]\label{prop:known}
Let $u\in\D_{\LL}(\R^N)\cap C(\R^N)$ be a nonnegative
weak supersolution of $\LL u\geq0$. If $u\not\equiv0$, then
$u>0$ in $\R^N$. If, in addition, $u\not\equiv0$ and $\LL u\geq u^q$ weakly
for some $q>0$, then, writing $m_u(R)=\min_{\overline{B_R}}u$,
\begin{equation}\label{eq:contact}
 m_u(R)^q\leq C\sum_{i=1}^{m}m_u(R/2)^{p_i-1}R^{-s_ip_i}
 \qquad(R>0).
\end{equation}
\end{proposition}

The positivity assertion and \eqref{eq:contact} follow from
\cite[Propositions 2.10 and 5.9]{DPQ}, respectively.
The constant in \eqref{eq:contact} depends only on $N$ and the
operator parameters, including $a_i$. We prove the exterior
comparison, power lower bound and doubling estimate below.

\begin{lemma}[Exterior comparison]\label{lem:exterior}
Suppose $u,v\in\D_{\LL}(\R^N)\cap C(\R^N)$, $u\geq0$,
$v(x)\to0$ as $|x|\to\infty$, and
\[
 \LL v\leq\LL u\quad\text{weakly in }\R^N\setminus\overline{B_{R_0}},
 \qquad v\leq u\quad\text{on }\overline{B_{R_0}}.
\]
Then $v\leq u$ in $\R^N$.
\end{lemma}
\begin{proof}
Fix $\delta>0$ and put $\psi=(v-u-\delta)_+$. Since
$v-u\leq0$ on $\overline{B_{R_0}}$, $u\geq0$ and $v\to0$
at infinity, continuity gives compact support for $\psi$
in the exterior region. Lipschitz truncation gives the
required local Sobolev regularity. Mollify $\psi$ with
nonnegative mollifiers of sufficiently small support to keep
the approximations inside the exterior region.
The smooth nonnegative approximations converge in the relevant
Sobolev norms on a fixed bounded neighborhood of $\supp\psi$.
For the nonlocal forms the cross terms are controlled by
the tail norm and local boundedness. If $K$ contains all
test supports and $K\Subset U$ with $U$ bounded, then for $x\in K$ and
$y\notin U$ the kernel is bounded by $C(1+|y|)^{-N-sp}$.
The cross contribution for a test difference $\xi$ is bounded
by $C\|\xi\|_{L^1(K)}$ using
$|J_p(a-b)|\leq C_p(|a|^{p-1}+|b|^{p-1})$.
On $U\times U$, H\"older's inequality gives continuity in
$W^{s,p}(U)$. The local terms are continuous in $W^{1,p}(U)$
by H\"older's inequality. We may therefore use $\psi$ as a
test function for every term.

Test $\LL v-\LL u\leq0$ with $\psi$. For each fractional
term the numerator of the resulting integrand is nonnegative:
\[
 [J_p(v(x)-v(y))-J_p(u(x)-u(y))]
 (\psi(x)-\psi(y))\geq0.
\]
Indeed, the difference of the two arguments of $J_p$ is
$(v-u)(x)-(v-u)(y)$, and truncation preserves its sign
whenever $\psi(x)-\psi(y)\ne0$.
For a local term, strict monotonicity of
$\xi\mapsto|\xi|^{p-2}\xi$ gives nonnegativity, and vanishing
of the term implies $\nabla\psi=0$ almost everywhere:
the Sobolev chain rule gives
$\nabla\psi=\mathbf 1_{\{v-u>\delta\}}(\nabla v-\nabla u)$,
and the local monotonicity product vanishes on $\{v-u>\delta\}$
only when $\nabla v=\nabla u$. Since all coefficients $a_i$
are positive, the tested inequality forces each term to vanish.
If $\psi$ is positive somewhere and $F\ne\varnothing$,
choose a ball compactly contained in $\{v-u>\delta\}$ and a
second ball far enough away that $v<\delta/2$ there.
Since $u\geq0$, on the second ball $v-u<\delta$.
On the product of these balls, both factors in the displayed
inequality are strictly positive by strict monotonicity of $J_p$.
The corresponding integral is positive, a contradiction.
If $F=\varnothing$, at least one local term is present, so
$\nabla\psi=0$ and compact support give $\psi=0$.
Thus $v-u\leq\delta$ in either case. Letting
$\delta\downarrow0$ completes the comparison.
\end{proof}

\subsection{A radial inversion formula}

For a unit vector $e$ and $0<\rho<1$, set
\[
 K_{s,p}(\rho)=\int_{S^{N-1}}|e-\rho\theta|^{-N-sp}\dd\theta.
\]
This function is independent of $e$. It is bounded for
$0<\rho\leq1/2$, and
\begin{equation}\label{eq:kernelbound}
 K_{s,p}(\rho)\leq C(1-\rho)^{-1-sp}
 \qquad(1/2<\rho<1).
\end{equation}
Indeed, using the angle $\vartheta$ between $e$ and $\theta$,
\[
 |e-\rho\theta|^2=(1-\rho)^2+2\rho(1-\cos\vartheta).
\]
The spherical integral is bounded by a constant times
\[
 \int_0^\pi
 \frac{\vartheta^{N-2}}{((1-\rho)^2+c\vartheta^2)^{(N+sp)/2}}
 \dd\vartheta
 \leq C(1-\rho)^{-1-sp},
\]
where the last step follows by scaling $\vartheta$ by $1-\rho$.
This argument is valid also for $N=2$.

\begin{lemma}[Radial inversion]\label{lem:inversion}
Let $0<s<1$, $p>1$, $|e|=1$, and $w(x)=f(|x|)\in L^{p-1}_{sp}(\R^N)$.
Suppose $f$ is $C^2$ near $R>0$ and $f'(R)<0$.
Then the principal value in \eqref{eq:frac} exists at $Re$, and
\begin{equation}\label{eq:inversion}
\begin{split}
 \A_{s,p}w(Re)
 =2R^{-sp}\int_0^1 \rho^{sp-1}K_{s,p}(\rho)
 \big[&J_p(f(R)-f(R/\rho))\\
 &-\rho^{N-sp}J_p(f(R\rho)-f(R))\big]\dd\rho .
\end{split}
\end{equation}
The bracket is integrated as a single expression.
If $\kappa(p-1)=N-sp$, homogeneity gives
\begin{equation}\label{eq:invcritical}
\begin{split}
 \A_{s,p}w(Re)
 =2R^{-sp}\int_0^1 \rho^{sp-1}K_{s,p}(\rho)
 \big[&J_p(f(R)-f(R/\rho))\\
 &-J_p(\rho^\kappa(f(R\rho)-f(R)))\big]\dd\rho .
\end{split}
\end{equation}
\end{lemma}
\begin{proof}
After scaling $y=Rz$, the truncated integral in \eqref{eq:frac}
is $2R^{-sp}$ times
\[
 \int_{|e-z|>\delta}
 \frac{J_p(f(R)-f(R|z|))}{|e-z|^{N+sp}}\dd z,
\]
where $\delta$ is the cutoff radius in the scaled variables.
We replace the restriction $|e-z|>\delta$ by the
inversion-invariant restriction
\[
 |e-z|/\sqrt{|z|}>\delta.
\]
The difference between the two integrals tends to zero as
$\delta\to0$. Indeed, on the symmetric difference of the
cutoff regions either $|e-z|\leq\delta$ or
$|e-z|^2\leq\delta^2|z|\leq\delta^2(1+|e-z|)$.
Thus $|e-z|\leq2\delta$ for small $\delta$ and
$\sqrt{|z|}=1+O(\delta)$. The two cutoff thresholds differ by
$O(\delta^2)$, so this symmetric difference lies in
\[
 \big\{z:\ \big||e-z|-\delta\big|\leq C\delta^2\big\},
\]
a shell of volume $O(\delta^{N+1})$ on which
$|e-z|\asymp\delta$. Since $f$ is Lipschitz near $R$,
$|f(R)-f(R|z|)|\leq C|e-z|$ there. The absolute value of
the integrand is therefore at most $C\delta^{p-1-N-sp}$.
Its integral over the shell is $O(\delta^{p-sp})\to0$,
as $p-sp>0$.

The new restriction is invariant under $z\mapsto z/|z|^2$,
because $|e-z/|z|^2|=|e-z|/|z|$ and
$|z/|z|^2|=1/|z|$. Split the integral into $|z|<1$ and
$|z|>1$ and parametrize the two regions by $z=\rho\theta$
and $z=\theta/\rho$, respectively, with $0<\rho<1$ and
$\theta\in S^{N-1}$. For the outer part,
\[
 |e-\theta/\rho|=\rho^{-1}|e-\rho\theta|,\qquad
 \dd z=\rho^{-N-1}\dd\rho\dd\theta,
\]
so its radial weight is $\rho^{sp-1}$; the inner part has
weight $\rho^{N-1}$. The angular restriction in both parts is
$|e-\rho\theta|>\delta\sqrt{\rho}$. Write
\[
 K_{s,p}^{\delta}(\rho)=
 \int_{\substack{\theta\in S^{N-1}\\
 |e-\rho\theta|>\delta\sqrt{\rho}}}
 |e-\rho\theta|^{-N-sp}\dd\theta .
\]
Before multiplication by $2R^{-sp}$, the sum of the two
truncated integrals is thus
\begin{align*}
 &\int_0^1 \rho^{N-1}K_{s,p}^{\delta}(\rho)
 J_p(f(R)-f(R\rho))\dd\rho\\
 &\quad+\int_0^1 \rho^{sp-1}K_{s,p}^{\delta}(\rho)
 J_p(f(R)-f(R/\rho))\dd\rho .
\end{align*}
By the oddness of $J_p$, this is the integral in
\eqref{eq:inversion} with $K_{s,p}^{\delta}$ in place of
$K_{s,p}$, without the prefactor $2R^{-sp}$. Note that
$0\leq K_{s,p}^{\delta}\leq K_{s,p}$ and
$K_{s,p}^{\delta}(\rho)\to K_{s,p}(\rho)$ for each $0<\rho<1$.

We verify integrability of the paired expression. Let
$h=1-\rho$ and write
\[
 P=f(R)-f(R/\rho),\qquad M=f(R\rho)-f(R).
\]
Near $\rho=1$, Taylor's formula gives
\[
 P=-Rf'(R)h+O(h^2),\qquad
 M=-Rf'(R)h+O(h^2),
\]
since $R/\rho-R=Rh+O(h^2)$ and $R\rho-R=-Rh$.
As $f'(R)<0$, both $P$ and $M$ are comparable to $h$,
and $|P-M|\leq Ch^2$. On the positive interval between
$P$ and $M$, $J_p'(t)=(p-1)t^{p-2}\leq Ch^{p-2}$,
also for $1<p<2$ by the lower bounds for $P$ and $M$.
Hence
\[
 \begin{aligned}
 |J_p(P)-\rho^{N-sp}J_p(M)|
 &\leq Ch^{p-2}|P-M|
   +|1-\rho^{N-sp}|\,|J_p(M)|\\
 &\leq Ch^p.
 \end{aligned}
\]
By \eqref{eq:kernelbound}, the absolute value of the paired
integrand near $\rho=1$ is bounded by $Ch^{p-1-sp}$.
This is integrable because $p-sp>0$, although the two
terms separately need not be absolutely integrable.

Away from $\rho=1$, local $L^{p-1}$ integrability controls
the integral on compact subintervals of $(0,1)$.
Near zero, $K_{s,p}$ is bounded, and the only terms requiring
control, apart from integrable constant multiples of
$\rho^{N-1}$ and $\rho^{sp-1}$, are
\[
 \int_0^{1/2}\rho^{N-1}|f(R\rho)|^{p-1}\dd\rho,\qquad
 \int_0^{1/2}\rho^{sp-1}|f(R/\rho)|^{p-1}\dd\rho.
\]
The substitution $t=R\rho$ shows that the first is finite
by local $L^{p-1}$ integrability. With $t=R/\rho$, the
second equals
$R^{sp}\int_{2R}^{\infty}t^{-1-sp}|f(t)|^{p-1}\dd t$,
which is finite by the tail condition. Dominated convergence
now gives \eqref{eq:inversion}, and the vanishing cutoff
error proves existence of the original principal value.
Finally, $\rho^{N-sp}=(\rho^\kappa)^{p-1}$ when
$\kappa(p-1)=N-sp$, and homogeneity of $J_p$ yields
\eqref{eq:invcritical}.
\end{proof}

\begin{remark}\label{rem:weak}
If $w$ is bounded and locally Lipschitz in $\R^N$ and its radial
profile is $C^2$ with strictly negative derivative on an exterior
region, the pointwise operator in Lemma \ref{lem:inversion}
represents the weak operator there. Indeed, on any compact
subannulus the estimates in the proof are uniform: the derivative
is bounded away from zero and the $C^2$ norm is bounded on a
slightly larger radial interval. The tail is controlled by
boundedness. The cutoff radius in the scaled variables is the
original cutoff radius divided by $R$, which tends to zero
uniformly on such a subannulus. The truncated operators are
therefore uniformly bounded and converge pointwise on the
support of each test function. For $\varphi\in C_c^\infty$ in that
region, symmetrization gives
\[
 \int_{\R^N}(\A_{s,p}^{(\delta)}w)\varphi\dd x
 =\iint_{|x-y|>\delta}
 \frac{J_p(w(x)-w(y))(\varphi(x)-\varphi(y))}
 {|x-y|^{N+sp}}\dd x\dd y ,
\]
where $\A_{s,p}^{(\delta)}$ is \eqref{eq:frac} with
$|x-y|>\delta$. The right-hand side converges absolutely:
near the diagonal its numerator is $O(|x-y|^p)$, and away
from the diagonal boundedness and compact support suffice.
Passing to the limit on both sides proves the assertion.
In particular, pointwise upper estimates for the barriers below
yield weak upper estimates on the same exterior regions.
For local terms the analogous assertion follows by integration
by parts, since the radial derivative is nonzero there and
the flux is continuously differentiable.
\end{remark}

\subsection{A one-sided estimate for noncritical operators}

For noncritical terms an upper bound suffices, even when the power $|x|^{-\kappa}$ fails to belong
to $L^{p_i-1}_{\mathrm{loc}}(\R^N)$ for a noncritical index.

\begin{lemma}[Uniform upper estimate]\label{lem:upper}
Let $|e|=1$ and let $w(x)=f(|x|)$ be bounded, nonnegative and locally Lipschitz,
with $f(R)>0$ for all sufficiently large $R$. Suppose
\[
 H_R(\rho)=\frac{f(R\rho)}{f(R)}
\]
satisfies, for all sufficiently large $R$,
\begin{equation}\label{eq:normalized}
 \|H_R\|_{C^2([1/2,2])}\leq C_0,\qquad
 -H_R'(\rho)\geq c_0>0\quad(1/2\leq\rho\leq2).
\end{equation}
Then for each $s\in(0,1)$ and $p>1$,
\begin{equation}\label{eq:upper}
 \A_{s,p}w(Re)\leq C R^{-sp}f(R)^{p-1}
\end{equation}
for sufficiently large $R$.
\end{lemma}
\begin{proof}
Divide the bracket in \eqref{eq:inversion} by $f(R)^{p-1}$.
For $1/2<\rho<1$, \eqref{eq:normalized} gives
$1-H_R(1/\rho),\ H_R(\rho)-1\asymp1-\rho$ uniformly in $R$.
Taylor's formula at $\rho=1$ gives
$|2-H_R(1/\rho)-H_R(\rho)|\leq C(1-\rho)^2$.
As in Lemma \ref{lem:inversion}, the mean value theorem yields
\[
 |J_p(1-H_R(1/\rho))-\rho^{N-sp}J_p(H_R(\rho)-1)|
 \leq C(1-\rho)^p.
\]
By \eqref{eq:kernelbound}, the contribution from $(1/2,1)$
is bounded independently of $R$.
For $0<\rho\leq1/2$, nonnegativity of $H_R$ implies
\[
 J_p(1-H_R(1/\rho))-\rho^{N-sp}J_p(H_R(\rho)-1)
 \leq 1+\rho^{N-sp}.
\]
Since $\rho^{sp-1}K_{s,p}(\rho)(1+\rho^{N-sp})$ is integrable
on $(0,1/2)$, the remaining contribution is bounded above
independently of $R$. Multiplication by $2R^{-sp}f(R)^{p-1}$
proves \eqref{eq:upper}.
\end{proof}

\subsection{Local radial flux identity}

For local terms we use the radial flux formula instead of
the inversion identity.

\begin{lemma}[Local radial operator]\label{lem:local}
Suppose $s_i=1$, write $p=p_i$, and let
$f(R)=R^{-\kappa}g(\log R)$ on an exterior interval, where
$g$ is $C^2$. Put $H(\ell)=\kappa g(\ell)-g'(\ell)$ and
assume $H>0$ there. Then
\begin{equation}\label{eq:localflux}
 -\Delta_p f(R)=
 R^{-N-d_i}\left[
 -d_i H(\log R)^{p-1}
 +(p-1)H(\log R)^{p-2}H'(\log R)\right].
\end{equation}
\end{lemma}
\begin{proof}
Writing $\ell=\log R$, one has
$f'(R)=-R^{-\kappa-1}H(\ell)$.
For a radial function with $f'<0$,
\[
 -\Delta_p f(R)
 =R^{1-N}\frac{\mathrm d}{\mathrm dR}
 \left(R^{N-1}(-f'(R))^{p-1}\right).
\]
The expression inside the derivative equals
$R^{N-1-(\kappa+1)(p-1)}H(\ell)^{p-1}
=R^{-d_i}H(\ell)^{p-1}$, since $s_i=1$.
Differentiating gives \eqref{eq:localflux}.
All differentiations are valid also for $1<p<2$ because $H>0$.
\end{proof}

\section{Construction of barriers and lower bounds}

We first obtain a power lower bound using only $\LL u\geq0$,
then improve it logarithmically using the critical reaction term.
We use barriers that are bounded near the origin.

\subsection{A corrected fundamental-solution barrier}

Fix the parameters in Theorem \ref{thm:main}.
Choose
\[
 0<\varepsilon<\min_{1\leq i\leq m}s_ip_i.
\]
Define
\[
 w_0(x)=
 \begin{cases}
 2,& |x|\leq1,\\
 |x|^{-\kappa}+|x|^{-\kappa-\varepsilon},&|x|>1.
 \end{cases}
\]
The function $w_0$ is positive, bounded and globally Lipschitz,
hence belongs to $\D_{\LL}(\R^N)$. For $0<s<1$, the integrand
of the local fractional seminorm is bounded near the diagonal
by $C|x-y|^{p-N-sp}$, which is integrable. Local $W^{1,p}$
regularity and the tail conditions follow from Lipschitz
continuity and boundedness, respectively. The same argument
applies to the logarithmic barrier below.

\begin{lemma}[Simultaneous strict subsolution barrier]\label{lem:negative}
There are $R_0>4$ and $c_i>0$ such that for $|x|\geq R_0$,
\begin{equation}\label{eq:negative}
 \A_{s_i,p_i}w_0(x)\leq
 \begin{cases}
 -c_i|x|^{-N-\varepsilon},&i\in\Istar,\\
 -c_i|x|^{-N-d_i},&i\notin\Istar .
 \end{cases}
\end{equation}
In particular, every summand is strictly negative on this exterior region.
\end{lemma}
\begin{proof}
For a local index, use Lemma \ref{lem:local} with
$g(\ell)=1+e^{-\varepsilon\ell}$. Then
\[
 H=\kappa+(\kappa+\varepsilon)e^{-\varepsilon\ell},
 \qquad H'=-\varepsilon(\kappa+\varepsilon)e^{-\varepsilon\ell}.
\]
Here $H$ is bounded above and below by positive constants.
If $d_i=0$, the second term of \eqref{eq:localflux} gives
the first estimate in \eqref{eq:negative}. If $d_i>0$,
the first term gives the second estimate, since $H'<0$.

For a fractional index, write $(s,p)=(s_i,p_i)$ and
$w_0(x)=f(|x|)$. Take $R>4$. Since $\kappa_i(p-1)=N-sp$,
by homogeneity, the bracket in \eqref{eq:inversion} equals
\[
 J_p(f(R)-f(R/\rho))
 -J_p(\rho^{\kappa_i}(f(R\rho)-f(R))).
\]
Split the integral at $\rho=1/R$. For $1/R\leq\rho<1$,
both radii lie in the power part of the profile (including
its continuous value at $1$).
Substituting $f(R)=R^{-\kappa}(1+R^{-\varepsilon})$ and
$f(R\rho)=R^{-\kappa}\rho^{-\kappa}(1+R^{-\varepsilon}\rho^{-\varepsilon})$
(and replacing $\rho$ by $1/\rho$ for the outer radius), we obtain
\begin{align*}
 f(R)-f(R/\rho)&=R^{-\kappa}P,\\
 \rho^{\kappa_i}(f(R\rho)-f(R))&=R^{-\kappa}\rho^{\kappa_i-\kappa}M,
\end{align*}
where
\[
 \begin{split}
 P&=1-\rho^\kappa+R^{-\varepsilon}(1-\rho^{\kappa+\varepsilon}),\\
 M&=1-\rho^\kappa+R^{-\varepsilon}\rho^{-\varepsilon}
 (1-\rho^{\kappa+\varepsilon}).
 \end{split}
\]
Both are positive. Since
\[
 M-P=R^{-\varepsilon}(\rho^{-\varepsilon}-1)
 (1-\rho^{\kappa+\varepsilon})>0,\qquad
 \rho^{\kappa_i-\kappa}\geq1,
\]
the bracket is negative throughout $[1/R,1)$.
On the fixed interval $[1/4,1/2]$, the quantities $P,M,\rho^{\kappa_i-\kappa}M$ are bounded
above and below by positive constants independent of $R$.
If $i\in\Istar$, then $M-P\geq cR^{-\varepsilon}$ on that interval.
If $i\notin\Istar$, then
\[
 \rho^{\kappa_i-\kappa}M-P\geq(\rho^{\kappa_i-\kappa}-1)P\geq c>0.
\]
The mean value theorem for $J_p$ on a fixed positive compact
interval, valid for all $p>1$, gives
\[
 J_p(P)-J_p(\rho^{\kappa_i-\kappa}M)
 \leq
 \begin{cases}-cR^{-\varepsilon},&i\in\Istar,\\-c,&i\notin\Istar.\end{cases}
\]
The integral $\int_{1/4}^{1/2}\rho^{sp-1}K_{s,p}(\rho)\dd\rho$
is finite and positive. On the rest of $[1/R,1)$ the bracket
is nonpositive. Integrating and multiplying by
$2R^{-sp-\kappa(p-1)}$, we bound the contribution of $[1/R,1)$
above by
\[
 \begin{cases}
 -cR^{-N-\varepsilon},&i\in\Istar,\\
 -cR^{-N-d_i},&i\notin\Istar,
 \end{cases}
\]
by \eqref{eq:balance}.

On $(0,1/R)$, use the bounded profile itself rather than
the singular power. Nonnegativity of $f$ and monotonicity
of $J_p$ give
\[
 \begin{split}
 &J_p(f(R)-f(R/\rho))
 -J_p(\rho^{\kappa_i}(f(R\rho)-f(R)))\\
 &\hspace{15mm}\leq(1+\rho^{\kappa_i(p-1)})f(R)^{p-1}
 \leq2f(R)^{p-1}.
 \end{split}
\]
The kernel is bounded on this interval, and its contribution
to \eqref{eq:inversion} is bounded above by
\[
 CR^{-sp}f(R)^{p-1}\int_0^{1/R}\rho^{sp-1}\dd\rho
 \leq CR^{-N-d_i-sp}.
\]
The two contributions give an upper bound of
$R^{-N-\varepsilon}(-c+CR^{\varepsilon-sp})$ if $d_i=0$,
and $R^{-N-d_i}(-c+CR^{-sp})$ if $d_i>0$.
Since $\varepsilon<sp$, in both cases the positive term in
parentheses is at most $c/2$ for sufficiently large $R$.
This proves \eqref{eq:negative}, with a common $R_0$ since
there are only finitely many indices.
\end{proof}

\subsection{Exact power lower bound and doubling}

\begin{proposition}[Exact power lower bound and doubling]\label{prop:power}
Suppose $u\in\D_{\LL}(\R^N)\cap C(\R^N)$ is nonnegative,
not identically zero, and $\LL u\geq0$ weakly.
Then there is $c_u>0$ such that
\begin{equation}\label{eq:power}
 u(x)\geq c_u(1+|x|)^{-\kappa}\qquad(x\in\R^N).
\end{equation}
Moreover, with a constant $C_H$ independent of $u$ and $R$,
\begin{equation}\label{eq:doubling}
 m_u(R/2)\leq C_Hm_u(R)\qquad(R>0).
\end{equation}
\end{proposition}
\begin{proof}
By Proposition \ref{prop:known}, $u>0$.
For every $A,\lambda>0$ the function $v(x)=Aw_0(x/\lambda)$
satisfies
\[
 \A_{s_i,p_i}v(x)=
 A^{p_i-1}\lambda^{-s_ip_i}\A_{s_i,p_i}w_0(x/\lambda)
 \leq0\qquad(|x|>\lambda R_0)
\]
for every $i$, by scaling and Lemma \ref{lem:negative}.
The inequality holds weakly by Remark \ref{rem:weak}.
The sign does not depend on the choice of $A,\lambda>0$.
For $\lambda=1$ choose $A=m_u(R_0)/2$. Since $w_0\leq2$,
we have $v\leq u$ on $\overline{B_{R_0}}$. Exterior comparison
gives $u\geq Aw_0$ everywhere. For $|x|>1$,
$w_0(x)\geq |x|^{-\kappa}\geq(1+|x|)^{-\kappa}$;
for $|x|\leq1$ the same lower bound follows from $w_0=2$.
This proves \eqref{eq:power} with $c_u=A$.

For arbitrary $R>0$ take $\lambda=R/(2R_0)$ and
$A=m_u(R/2)/2$. Again $v\leq u$ on $\overline{B_{R/2}}$.
Exterior comparison gives $u\geq v$ everywhere.
The profile $w_0$ is nonincreasing, so taking minima on
$\overline{B_R}$ yields
\[
 m_u(R)\geq \tfrac12 m_u(R/2)w_0(2R_0 e),\qquad |e|=1.
\]
Since $w_0(2R_0 e)>0$, this yields \eqref{eq:doubling}
with $C_H=2/w_0(2R_0 e)$. No Hadamard bound was needed
for either estimate.
\end{proof}

By \eqref{eq:doubling},
$m_u(R/2)^{p_i-1}\leq C_H^{p_i-1}m_u(R)^{p_i-1}$.
In \eqref{eq:contact}, absorb these finitely many factors
$C_H^{p_i-1}$ into $C$ and divide by $m_u(R)^q>0$ to obtain
\begin{equation}\label{eq:contr}
 1\leq C\sum_{i=1}^{m}
 m_u(R)^{p_i-1-q}R^{-s_ip_i}\qquad(R>0)
\end{equation}
for positive weak supersolutions of $\LL u\geq u^q$.

\subsection{A logarithmically improved barrier}

Choose
\begin{equation}\label{eq:alpha}
 0<\alpha\leq\min\left\{1,\min_{i\in\Istar}\frac1{p_i-1}\right\}.
\end{equation}
Then $t^\alpha$ is concave and $\alpha(p_i-1)-1\leq0$
for all $i\in\Istar$; the latter condition will bound the
logarithmic factor in \eqref{eq:logcrit}.
Define
\begin{equation}\label{eq:w1}
 w_1(x)=
 \begin{cases}
 \exp(-\kappa),& |x|\leq \exp(1),\\
 |x|^{-\kappa}(\log|x|)^\alpha,&|x|>\exp(1).
 \end{cases}
\end{equation}
The function is positive, bounded, globally Lipschitz,
and belongs to $\D_{\LL}(\R^N)$. It tends to zero at infinity
and has strictly negative radial derivative for all sufficiently
large radii.

\begin{lemma}[Logarithmic barrier estimate]\label{lem:log}
For each $i\in\Istar$ there is $C_i>0$ such that
\begin{equation}\label{eq:logcrit}
 \A_{s_i,p_i}w_1(x)\leq
 C_i|x|^{-N}(\log|x|)^{\alpha(p_i-1)-1}
\end{equation}
for sufficiently large $|x|$. For $i\notin\Istar$,
\begin{equation}\label{eq:lognoncrit}
 \A_{s_i,p_i}w_1(x)\leq
 C_i|x|^{-N-d_i}(\log|x|)^{\alpha(p_i-1)}
\end{equation}
for sufficiently large $|x|$.
\end{lemma}
\begin{proof}
For a local index, apply Lemma \ref{lem:local} with
$g(\ell)=\ell^\alpha$. Then, as $\ell\to\infty$,
\[
 H(\ell)=\kappa\ell^\alpha-\alpha\ell^{\alpha-1}
 \asymp\ell^\alpha,\qquad
 H'(\ell)=\alpha\kappa\ell^{\alpha-1}
 -\alpha(\alpha-1)\ell^{\alpha-2}=O(\ell^{\alpha-1}).
\]
In particular $H>0$ for large $\ell$. For $i\in\Istar$,
formula \eqref{eq:localflux} gives \eqref{eq:logcrit}.
For $i\notin\Istar$, the first term of the bracket in
\eqref{eq:localflux} is nonpositive and the second is
$O(\ell^{\alpha(p_i-1)-1})$; this proves
\eqref{eq:lognoncrit} (and in fact a stronger upper estimate).

Now fix a critical fractional index and write its parameters as $(s,p)$.
Let $R=|x|$, $L=\log R$ and $h=-\log\rho$.
Split at $h=L/2$, equivalently $\rho=R^{-1/2}$.
For $0<h\leq L/2$, the radii $R/\rho\geq R$ and
$R\rho=e^{L-h}\geq\sqrt R$ both lie in the logarithmic
part of \eqref{eq:w1} for large $R$.
On the complementary interval the integral of the weighted
kernel is $O(R^{-sp/2})$. In the first interval, the arguments
of $J_p$ in \eqref{eq:invcritical} are $R^{-\kappa}P$ and
$R^{-\kappa}M$, where
\begin{equation}\label{eq:PM}
 P=L^\alpha-e^{-\kappa h}(L+h)^\alpha,\qquad
 M=(L-h)^\alpha-e^{-\kappa h}L^\alpha .
\end{equation}
Put $b(h)=1-e^{-\kappa h}$. For all sufficiently large $L$,
\begin{equation}\label{eq:comparable}
 cL^\alpha b(h)\leq M\leq P\leq L^\alpha b(h)
 \qquad(0<h\leq L/2).
\end{equation}
The upper bound for $P$ follows from $(L+h)^\alpha\geq L^\alpha$.
Concavity gives $L^\alpha-(L-h)^\alpha\geq (L+h)^\alpha-L^\alpha$.
Consequently
\[
 P-M\geq b(h)[(L+h)^\alpha-L^\alpha]>0.
\]
For the lower bound, $\log(1-h/L)\geq-2h/L$ on
$0<h\leq L/2$. For $L\geq4\alpha/\kappa$,
\[
 (1-h/L)^\alpha\geq e^{-2\alpha h/L}\geq e^{-\kappa h/2}.
\]
Thus $e^{-\kappa h}L^\alpha\leq e^{-\kappa h/2}(L-h)^\alpha$.
Using $(L-h)^\alpha\geq2^{-\alpha}L^\alpha$, we obtain
\[
 M\geq (L-h)^\alpha(1-e^{-\kappa h/2})
 \geq 2^{-\alpha-1}L^\alpha b(h).
\]
This proves \eqref{eq:comparable}.

Next, from \eqref{eq:PM},
\begin{align*}
 P-M={}&b(h)[(L+h)^\alpha-L^\alpha]\\
       &+2L^\alpha-(L+h)^\alpha-(L-h)^\alpha .
\end{align*}
Since $[L-h,L+h]\subset[L/2,3L/2]$, the first two
derivatives of $t^\alpha$ are bounded there by
$CL^{\alpha-1}$ and $CL^{\alpha-2}$, respectively, in
absolute value. Taylor's formula gives
\[
 (L+h)^\alpha-L^\alpha\leq CL^{\alpha-1}h,\qquad
 0\leq2L^\alpha-(L+h)^\alpha-(L-h)^\alpha
 \leq CL^{\alpha-2}h^2.
\]
For $L\geq2$ and $0<h\leq L/2$, one has $h/L\leq Cb(h)$:
for $h\leq1$ use $b(h)\geq ch$, and for $h\geq1$ use
$b(h)\geq1-e^{-\kappa}$. It follows that
\begin{equation}\label{eq:diff}
 0\leq P-M\leq CL^{\alpha-1}h\,b(h).
\end{equation}
Since $J_p'(t)=(p-1)t^{p-2}$ for $t>0$, \eqref{eq:comparable}
bounds its supremum on $[M,P]$ by
$CL^{\alpha(p-2)}b(h)^{p-2}$. Here we use the upper bound
for $p\geq2$ and the positive lower bound for $1<p<2$.
The mean value theorem and \eqref{eq:diff} now give
\begin{equation}\label{eq:Jdiff}
 0\leq J_p(P)-J_p(M)
 \leq CL^{\alpha(p-1)-1}h\,b(h)^{p-1}.
\end{equation}

By homogeneity and $\kappa(p-1)+sp=N$, the factor outside
the integral in \eqref{eq:invcritical} is $2R^{-N}$ once
$R^{-\kappa}$ has been taken out of the two arguments of $J_p$.
It follows from \eqref{eq:Jdiff} that the contribution of
$R^{-1/2}\leq\rho<1$ is bounded above by
\[
 CR^{-N}L^{\alpha(p-1)-1}
 \int_0^1\rho^{sp-1}K_{s,p}(\rho)
 |\log\rho|(1-\rho^\kappa)^{p-1}\dd\rho .
\]
The integral is finite: near $\rho=1$ both $|\log\rho|$
and $1-\rho^\kappa$ are comparable to $1-\rho$, so the
integrand is bounded by $C(1-\rho)^{p-1-sp}$ with
$p-1-sp>-1$. Near zero it is bounded by the integrable
function $C\rho^{sp-1}|\log\rho|$ since $sp>0$.

It remains to estimate $0<\rho<R^{-1/2}$. Here we use
the full bounded profile $f$ of \eqref{eq:w1}.
By nonnegativity of $f$ and monotonicity of $J_p$, the
bracket in \eqref{eq:invcritical} is bounded above by
\[
 (1+\rho^{\kappa(p-1)})f(R)^{p-1}
 \leq 2R^{-\kappa(p-1)}L^{\alpha(p-1)}.
\]
Consequently this part of \eqref{eq:invcritical} is at most
\[
 CR^{-N}L^{\alpha(p-1)}
 \int_0^{R^{-1/2}}\rho^{sp-1}\dd\rho
 \leq CR^{-N}L^{\alpha(p-1)}R^{-sp/2}.
\]
Since $LR^{-sp/2}$ is bounded for large $R$, this is at most
$CR^{-N}L^{\alpha(p-1)-1}$. Combining the two regions
proves \eqref{eq:logcrit}.

For a noncritical fractional index, the normalized profile on $[1/2,2]$
is
\[
 H_R(\rho)=\rho^{-\kappa}
 \left(1+\frac{\log\rho}{\log R}\right)^\alpha
\]
for large $R$. The factor $1+\log\rho/\log R$ converges
uniformly to one on $[1/2,2]$ and its first two derivatives,
$1/(\rho\log R)$ and $-1/(\rho^2\log R)$, tend uniformly
to zero. By the chain and product rules, $H_R$ converges
in $C^2([1/2,2])$ to $\rho^{-\kappa}$.
Since $\kappa\rho^{-\kappa-1}$ has a positive minimum on
$[1/2,2]$, condition \eqref{eq:normalized} holds for large $R$.
Lemma \ref{lem:upper} and \eqref{eq:balance} give
\eqref{eq:lognoncrit}.
\end{proof}

\subsection{Leading logarithmic coefficient}

\begin{proposition}[Leading logarithmic coefficient]\label{prop:asymptotic}
For every critical index $i\in\Istar$ and every unit vector $e$,
\begin{equation}\label{eq:asymptotic}
 \lim_{R\to\infty}
 \frac{\A_{s_i,p_i}w_1(Re)}
 {R^{-N}(\log R)^{\alpha(p_i-1)-1}}
 =\alpha(p_i-1)\,\mathfrak b_i>0,
\end{equation}
where, writing $(s,p)=(s_i,p_i)$,
\[
 \mathfrak b_i=
 \begin{cases}
 2\displaystyle\int_0^1\rho^{sp-1}K_{s,p}(\rho)
 (-\log\rho)(1-\rho^\kappa)^{p-1}\dd\rho,&s<1,\\[2mm]
 \kappa^{p-1},&s=1 .
 \end{cases}
\]
\end{proposition}
\begin{proof}
For local terms, apply \eqref{eq:localflux}
with $d_i=0$, $H(\ell)/\ell^\alpha\to\kappa$, and
$H'(\ell)/\ell^{\alpha-1}\to\alpha\kappa$.

For a fractional index use the notation of Lemma \ref{lem:log}.
For fixed $h>0$, Taylor expansion of $(L\pm h)^\alpha$
in \eqref{eq:PM} gives
\begin{align*}
 P&=b(h)L^\alpha-\alpha he^{-\kappa h}L^{\alpha-1}
       +O_h(L^{\alpha-2}),\\
 M&=b(h)L^\alpha-\alpha hL^{\alpha-1}+O_h(L^{\alpha-2}).
\end{align*}
Subtracting yields $P-M=\alpha h b(h)L^{\alpha-1}+O_h(L^{\alpha-2})$.
Also $P/L^\alpha,M/L^\alpha\to b(h)>0$.
The mean value theorem for $J_p$ between the normalized
arguments $M/L^\alpha$ and $P/L^\alpha$ gives
\[
 \frac{J_p(P/L^\alpha)-J_p(M/L^\alpha)}
 {(P-M)/L^\alpha}\longrightarrow(p-1)b(h)^{p-2}.
\]
By homogeneity and the expansion of $P-M$,
\[
 L^{1-\alpha(p-1)}[J_p(P)-J_p(M)]
 \longrightarrow\alpha(p-1)h b(h)^{p-1}.
\]
By \eqref{eq:Jdiff}, the normalized integrand is bounded by
$C\rho^{sp-1}K_{s,p}(\rho)|\log\rho|(1-\rho^\kappa)^{p-1}$
on $h\leq L/2$. Its integrability was established in Lemma
\ref{lem:log}. Extend the integrand by zero outside that
interval and apply dominated convergence.

For $0<\rho<R^{-1/2}$, an absolute bound is needed to pass
to the limit. The profile in \eqref{eq:w1} satisfies
\[
 0\leq \rho^\kappa R^\kappa f(R\rho)
 = (R\rho)^\kappa f(R\rho)
 \leq \max\{1,L^\alpha\}.
\]
Indeed the product equals $(\log(R\rho))^\alpha$ when
$R\rho>\exp(1)$, and is at most one otherwise. Also
$R^\kappa f(R/\rho)=e^{-\kappa h}(L+h)^\alpha
\leq C L^\alpha$ for $L\geq1$, since
$e^{-\kappa h}(1+h)^\alpha$ is bounded on $[0,\infty)$.
Since $R^\kappa f(R)=L^\alpha$, the two arguments in
\eqref{eq:invcritical} are bounded in absolute value by
$CR^{-\kappa}L^\alpha$. Using $sp+\kappa(p-1)=N$ and
the kernel mass $O(R^{-sp/2})$, we bound the absolute
contribution from this interval, normalized by
$R^{-N}L^{\alpha(p-1)-1}$, by
$CL R^{-sp/2}\to0$. This proves \eqref{eq:asymptotic}.
For fractional indices the kernel estimates give finiteness
of $\mathfrak b_i$, and the integrand gives strict positivity.
\end{proof}

\begin{remark}[Derivative of the fundamental coefficient]
For a fixed critical fractional index $i$, write $(s,p)=(s_i,p_i)$ and define for
$0<\beta<N/(p-1)$
\[
 C_{s,p}(\beta)=2\int_0^1 \rho^{sp-1}K_{s,p}(\rho)
 (1-\rho^\beta)^{p-1}
 (1-\rho^{N-sp-\beta(p-1)})\dd\rho.
\]
By Lemma \ref{lem:inversion}, this is the coefficient in
$\A_{s,p}(|x|^{-\beta})=C_{s,p}(\beta)|x|^{-sp-\beta(p-1)}$
away from the origin. In particular $C_{s,p}(\kappa)=0$.
To justify differentiation, fix a compact interval
$[\kappa-\delta,\kappa+\delta]\subset(0,N/(p-1))$
with $(p-1)\delta<sp$. For $\rho$ near one,
$1-\rho^\beta\asymp1-\rho$ uniformly on the interval.
The derivatives of the first and second factors are,
respectively, $O((1-\rho)^{p-1})$ and $O(1-\rho)$,
while the undifferentiated second factor is $O(1-\rho)$.
Thus the derivative of the product is $O((1-\rho)^p)$,
which is integrable against the kernel by \eqref{eq:kernelbound}.
Near zero, the derivative of the full integrand is bounded by
$C\rho^{sp-1-(p-1)\delta}(1+|\log\rho|)$, also integrable.
We may therefore differentiate under the integral. At
$\beta=\kappa$ only the derivative of the second factor
contributes, so
\[
 C_{s,p}'(\kappa)=-(p-1)\mathfrak b_i<0.
\]
Consequently the limit in \eqref{eq:asymptotic} is
$-\alpha C_{s,p}'(\kappa)$.
For a critical local index, the analogous coefficient is
$C_{1,p}(\beta)=\beta^{p-1}(N-p-(p-1)\beta)$,
whose derivative at $\kappa$ gives the same identity.
This identifies the logarithmic correction with the
first variation of the fundamental power coefficient.
\end{remark}

\subsection{Logarithmic improvement of the lower bound}

\begin{proposition}[Logarithmic enhancement]\label{prop:log}
If $u\in\D_{\LL}(\R^N)\cap C(\R^N)$ is a nontrivial
nonnegative weak supersolution of $\LL u\geq u^{\qs}$,
then there exist $c>0$ and $R_1>1$ such that
\begin{equation}\label{eq:loglower}
 u(x)\geq c|x|^{-\kappa}(\log|x|)^\alpha
 \qquad(|x|\geq R_1),
\end{equation}
where $\alpha$ satisfies \eqref{eq:alpha}.
In particular,
\begin{equation}\label{eq:minlog}
 m_u(R)\geq cR^{-\kappa}(\log R)^\alpha
 \qquad\text{for all sufficiently large }R.
\end{equation}
\end{proposition}
\begin{proof}
By Proposition \ref{prop:power} and $\kappa\qs=N$,
\begin{equation}\label{eq:source}
 u(x)^{\qs}\geq c_1|x|^{-N}
 \qquad\text{for all sufficiently large }|x|.
\end{equation}
For a critical index, $\alpha(p_i-1)-1\leq0$.
For a noncritical index, $d_i>0$, and
$R^{-d_i}(\log R)^{\alpha(p_i-1)}$ is bounded for large $R$.
Consequently Lemma \ref{lem:log} and homogeneity give
\[
 \LL(Bw_1)(x)\leq
 |x|^{-N}\sum_{i=1}^{m}C_i B^{p_i-1}
 \qquad\text{for all sufficiently large }|x|.
\]
The radius beyond which this estimate holds is independent
of $B>0$; the coefficients $a_i$ are absorbed into $C_i$.
Fix $R_1$ so that this estimate and \eqref{eq:source} hold and
$w_1$ is decreasing radially for $|x|\geq R_1$. Take the
$C_i$ positive, enlarging them if necessary, and choose
$B>0$ such that
\[
 B\leq\min\left\{1,\
 \min_{1\leq i\leq m}\left(\frac{c_1}{mC_i}\right)^{1/(p_i-1)},\
 \frac{m_u(R_1)}{\max_{\overline{B_{R_1}}}w_1}\right\}.
\]
Such a positive $B$ exists because $R_1$ is fixed and
$m_u(R_1)>0$. The middle term ensures
$\sum_i C_iB^{p_i-1}\leq c_1$ and the last ensures
$Bw_1\leq u$ on $\overline{B_{R_1}}$.
The pointwise estimate implies the weak inequality
$\LL(Bw_1)\leq u^{\qs}\leq\LL u$ on the exterior
by Remark \ref{rem:weak}.
Lemma \ref{lem:exterior} now yields $u\geq Bw_1$ in $\R^N$,
which proves \eqref{eq:loglower}.
Since $w_1$ is radially decreasing outside $B_{R_1}$,
\[
 m_u(R)\geq\min\{m_u(R_1),BR^{-\kappa}(\log R)^\alpha\}.
\]
As $m_u(R_1)>0$, the second term is smaller for large $R$, giving \eqref{eq:minlog} for
sufficiently large $R$.
\end{proof}

\section{Proof of the main results and applications}

\subsection{The critical endpoint}

\begin{proof}[Proof of Theorem \ref{thm:main}]
Suppose that $u\not\equiv0$.
By Proposition \ref{prop:known}, $u>0$ in $\R^N$.
Combining \eqref{eq:contr} at $q=\qs$ with
Proposition \ref{prop:log}, we have
\begin{equation}\label{eq:finalcontact}
 1\leq C\sum_{i=1}^{m}
 m_u(R)^{p_i-1-\qs}R^{-s_ip_i},
 \qquad
 m_u(R)\geq cR^{-\kappa}(\log R)^\alpha
\end{equation}
for all sufficiently large $R$.

Fix an index $i$. If $p_i-1\geq\qs$, then
$0<m_u(R)\leq u(0)$ gives
\[
 m_u(R)^{p_i-1-\qs}R^{-s_ip_i}
 \leq u(0)^{p_i-1-\qs}R^{-s_ip_i}\longrightarrow0.
\]
For $p_i-1<\qs$, the lower bound in \eqref{eq:finalcontact} gives
\begin{align*}
 m_u(R)^{p_i-1-\qs}R^{-s_ip_i}
 &\leq C R^{\kappa(\qs-p_i+1)-s_ip_i}
 (\log R)^{-\alpha(\qs-p_i+1)}\\
 &=C R^{-d_i}(\log R)^{-\alpha(\qs-p_i+1)}
 \longrightarrow0,
\end{align*}
where $\kappa(\qs-p_i+1)-s_ip_i=-d_i$ by
$\kappa\qs=N$ and \eqref{eq:balance}.
For $i\in\Istar$, $\qs-p_i+1=s_ip_i/\kappa>0$, and
decay follows from the logarithmic factor even though $d_i=0$.
Every term of the finite sum in \eqref{eq:finalcontact} tends
to zero. This is a contradiction, so $u\equiv0$.
\end{proof}

\subsection{The full existence--nonexistence dichotomy}

\begin{proof}[Proof of Corollary \ref{cor:sharp}]
For $0<q<\qs$, suppose a nontrivial nonnegative continuous
weak supersolution exists in $\D_{\LL}(\R^N)$.
It is positive by Proposition \ref{prop:known}.
In \eqref{eq:contr}, the summands with $p_i-1\geq q$
tend to zero since $m_u(R)\leq u(0)$. For the remaining
indices, \eqref{eq:power} bounds the summands above by
$CR^{\kappa(q-p_i+1)-s_ip_i}
=CR^{\kappa(q-\qs)-d_i}$, which tends to zero.
This contradicts \eqref{eq:contr}. Theorem \ref{thm:main}
covers equality. For $q>\qs$ we use the existence result
in the same weak supersolution class from
\cite[Theorem 1.1 and Remark 2.4]{DPQ}.
\end{proof}

\subsection{Representative examples}

\begin{example}[Different homogeneities and a nonintegrable power]
In $\R^3$, consider
\[
 \LL u=\A_{1/2,2}u+\A_{1/3,3}u.
\]
The fundamental decay exponents are $\kappa_1=2$ and
$\kappa_2=1$, so $\kappa=2$, $q_*=3/2$ and
$d_2=2$. The untruncated power $|x|^{-2}$ does not belong
to $L^{p_2-1}_{\mathrm{loc}}(\R^3)$ because its square is
not integrable near zero. Nevertheless, the one-sided
estimate of Lemma \ref{lem:upper} applies to the bounded
barriers, and Theorem \ref{thm:main} rules out nontrivial
nonnegative continuous weak supersolutions at $q=3/2$.
\end{example}

\begin{example}[Coincident fundamental decay exponents]
In $\R^3$, take $(s_1,p_1)=(3/4,2)$ and
$(s_2,p_2)=(3/10,5/2)$. Both fundamental decay exponents
are $3/2$, and hence $\qs=2$ and $\Istar=\{1,2\}$.
For the two barriers we may
take, for instance, $\varepsilon=1/4$ and $\alpha=1/2$.
Theorem \ref{thm:main} gives nonexistence at $q=2$.
\end{example}

\begin{example}[A local--fractional sum]
In $\R^3$, take $\LL=-\Delta_2+\A_{1/3,3}$.
Here $\kappa_1=1$ and $\kappa_2=1$, so both indices are
critical and $q_*=3$. The local flux identity and the
fractional inversion estimate apply simultaneously.
Theorem \ref{thm:main} excludes nontrivial nonnegative
continuous weak supersolutions at $q=3$.
\end{example}

\begin{example}[Singular and degenerate fractional terms]
In $\R^3$, consider
\[
 \LL u=\A_{1/2,3/2}u+\A_{1/2,4}u.
\]
Here $\kappa_1=9/2$, $\kappa_2=1/3$, and $\qs=2/3$.
Theorem \ref{thm:main} applies even though the reaction is
sublinear and the exponents satisfy $p_1<2<p_2$.
\end{example}

\subsection{Scope and limitations}

\begin{remark}[Scope of the argument]
Only the barriers are radial; no symmetry, global boundedness
or finite energy of $u$ is assumed. The endpoint proof uses
the strong minimum principle and contact estimate of \cite{DPQ},
which also supplies the supercritical existence assertion in
Corollary \ref{cor:sharp}. The coefficients are arbitrary fixed
positive constants. The argument is not intended to cover
discontinuous supersolutions, the regime $\max_i s_ip_i\geq N$,
or infinite sums.
\end{remark}

\begin{remark}[The two barrier mechanisms]
The correction $r^{-\kappa-\varepsilon}$ in $w_0$ creates
a negative term of order $r^{-N-\varepsilon}$, which
dominates the possible positive flattening error of order
$r^{-N-s_ip_i}$ for each critical operator.
The factor $(\log r)^\alpha$ in $w_1$ improves the lower
bound, while each critical operator applied to $w_1$ is bounded
above by $Cr^{-N}$. Both estimates concern the full nonlinear
profile, not the sum of the operators applied to its separate
power terms.
\end{remark}

\section*{AI disclosure}

The author used ChatGPT (OpenAI) to explore mathematical arguments,
check derivations, search the literature, and assist with English
drafting. All mathematical derivations have been independently verified and rechecked by the author, who takes full responsibility for the mathematical content and the final manuscript.

\section*{Data availability}

No data sets were generated or analyzed in this study.

\section*{Conflict of interest}

The author declares no conflict of interest.

\end{document}